\documentclass[11pt,a4paper]{article}

\usepackage[T1]{fontenc}
\usepackage[utf8]{inputenc}
\usepackage{lmodern}
\usepackage{amsmath,amssymb,amsthm,mathtools}
\usepackage{geometry}
\usepackage[colorlinks=true, linkcolor=blue, citecolor=blue, urlcolor=blue]{hyperref}
\numberwithin{equation}{section}
\makeatletter
\g@addto@macro\normalsize{%
  \abovedisplayskip=8pt plus 3pt minus 2pt
  \belowdisplayskip=8pt plus 3pt minus 2pt
  \abovedisplayshortskip=3pt plus 2pt minus 1pt
  \belowdisplayshortskip=4pt plus 3pt minus 2pt}
\makeatother
\newtheorem{theorem}{Theorem}[section]
\newtheorem{lemma}[theorem]{Lemma}

\newtheorem{corollary}[theorem]{Corollary}
\theoremstyle{definition}

\theoremstyle{remark}

\newtheorem*{remark*}{Remark}

\title{\vspace{-21pt}A Generic Twisted \(dd^c\)-Lemma on Compact\\
Locally Conformally K\"ahler Manifolds}
\author{Chen Pan\thanks{School of Mathematics, Sichuan University, Chengdu, China.
E-mail: \texttt{2026322010031@stu.scu.edu.cn}.}
\and Li Sheng\thanks{School of Mathematics, Sichuan University, Chengdu, China. E-mail: \texttt{lsheng@scu.edu.cn}.}}
\date{}

\hypersetup{
pdftitle={A Generic Twisted dd-c Lemma on Compact Locally Conformally Kahler Manifolds},
pdfauthor={Chen Pan, Li Sheng},
pdfsubject={Twisted cohomology of compact locally conformally Kahler manifolds},
pdfkeywords={locally conformally Kahler manifold, weight bundle, twisted dd-c lemma, Bott-Chern cohomology}
}
\begin{document}
\maketitle
\vspace{-11pt}
\begin{abstract}
Let \(M\) be a compact connected complex manifold of complex dimension
\(n\ge2\) with a locally conformally K\"ahler structure \((\omega,\theta)\),
and let \(L\) be the complex weight bundle. For all \(a\in\mathbb C\)
outside a locally finite set, we prove the \(d_{a\theta}d^c_{a\theta}\)-lemma
in every degree. In particular, for all real \(a\) outside a discrete
countable set, every \(d_{a\theta}\)-exact \((1,1)\)-form is of the form
\(d_{a\theta}d^c_{a\theta}f\). This settles Conjecture~1.6 of Ornea,
Verbitsky and Vuletescu \cite{OVV18}. The K\"ahler Laplacian on the covering
induces an operator \(\widetilde\Delta_a\) from weight \(a\) to weight \(a-1\).
On \(k\)-forms, its kernel is \(d_{a\theta}\)-closed when
\(2\operatorname{Re}a=k+1-n\), and its adjoint is
\(\widetilde\Delta_{a+1}\) when \(2\operatorname{Re}a=k-n\).
Two applications of the analytic Fredholm theorem give
\(\ker\widetilde\Delta_a\subseteq\ker d_{a\theta}\) and the direct sum
\(\Lambda^k_{\mathbb C}M=\ker\widetilde\Delta_a\oplus
\operatorname{im}\widetilde\Delta_{a+1}\) for generic \(a\).
For generic \(a\), we obtain Lefschetz isomorphisms for Morse--Novikov and twisted Bott--Chern
cohomology. If \(\omega=d_\theta\alpha\), both cohomologies vanish outside
the middle degree for generic \(a\).
\end{abstract}
\vspace{0.4em}
\par\vspace{0.3em}

\section{Introduction}
\label{sec:intro}
Let \((M,I,g)\) be a compact connected Hermitian manifold of complex dimension
\(n\ge2\), with fundamental form \(\omega(X,Y)=g(IX,Y)\). The metric is
\emph{locally conformally K\"ahler} (LCK) if there is a closed real one-form
\(\theta\), called the Lee form, such that \(d\omega=\theta\wedge\omega\).
Let \(L\) be the complex weight bundle. For \(a\in\mathbb C\), the flat
connection on \(L^a\) in the weight frame of \(g\) is \(d_{a\theta}\)
\cite[Definition~1.1]{OVV18}. Following
\cite[Definition~3.16, Remark~4.14 and Section~12.3.4]{OVbook}, we write
\[
d_{a\theta}=d-a\theta\wedge,\qquad
d^c_{a\theta}=d^c-a\theta^c\wedge,\qquad
d^c=i(\bar\partial-\partial),\qquad \theta^c=-\theta\circ I.
\]

A set of weights in \(\mathbb C\) is \emph{locally finite} if its
intersection with every compact subset of \(\mathbb C\) is finite.
Its real points then form a discrete, at most countable set. For each
result below, the weights excluded in the proof form the
\emph{exceptional set}. We call the remaining weights \emph{generic}.
The conclusion may still hold at an exceptional weight.

For \(\theta=0\) we have the classical \(dd^c\)-lemma \cite{DGMS75}.
Ornea and Verbitsky \cite[Theorem~4.7]{OV09} related the twisted
Bott--Chern and Morse--Novikov classes by the natural map
\[
H^{1,1}_{BC}(M,L)\longrightarrow H^2(M,L),\qquad
[\omega]_{BC}\longmapsto[\omega]_{MN}.
\]
Injectivity can fail at a prescribed weight
\cite[Section~5.2, Proposition~5.5, Remark~5.6 and Proposition~5.7]{Goto14}.
Ornea, Verbitsky and Vuletescu \cite[Conjecture~1.6, p.~411]{OVV18}
asked whether the map for \(L^a\) is injective outside a discrete countable
set of real weights. For LCK manifolds with proper potential \cite{OV10},
they proved that \(H^{p,q}_{BC}(M,L^a)=0\) for all \(p,q\) and generic
\(a\in\mathbb C\) \cite[Corollary~4.2 and Remark~4.3]{OVV18}.
We prove the following result without assuming the existence of a potential.

\begin{theorem}\label{thm:main}
Let \((M,\omega,\theta)\) be a compact LCK manifold.
For every \(a\in\mathbb C\) outside a locally finite set, we have in every degree
\begin{equation}\label{eq:ddc}
\operatorname{im}d_{a\theta}\cap\ker d^c_{a\theta}
=\operatorname{im}(d_{a\theta}d^c_{a\theta})
=\ker d_{a\theta}\cap\operatorname{im}d^c_{a\theta}.
\end{equation}
\end{theorem}

\begin{corollary}[Ornea--Verbitsky--Vuletescu conjecture]\label{cor:OVV}
Let \((M,\omega,\theta)\) be a compact LCK manifold.
For every \(a\in\mathbb R\) outside a discrete countable set, each
\(d_{a\theta}\)-exact complex \((1,1)\)-form \(\eta\) satisfies
\[
\eta=d_{a\theta}d^c_{a\theta}f,\qquad f\in C^\infty(M,\mathbb C).
\]
If \(\eta\) is real, \(f\) can be taken real.
\end{corollary}

In general, the twisted Bott--Chern cohomology does not necessarily
vanish for generic weights. For example, on the blow-up of a Hopf
manifold of complex dimension \(n\ge3\) at one point, the exceptional
divisor provides a nonzero class in \(H^{1,1}_{BC}(M,L^a)\) for every
\(a\in\mathbb C\). See Section~\ref{sec:lefschetz}.

When \(a\) is real and \(\theta=d\nu\) globally, \(d_{a\theta}=e^{a\nu}d e^{-a\nu}\)
is Witten's deformed differential \cite[p.~665, (11)--(12)]{Witten82}.
The Laplacian \(d_{a\theta}d^*_{a\theta}+d^*_{a\theta}d_{a\theta}\) acts at a
fixed weight. For complex \(a\), the adjoint in the metric \(g\) is
\(d^*_{a\theta}=d^*-\bar a\,\iota_{\theta^\sharp}\).
For Witten's deformation associated with a closed real
one-form and a complex parameter, see
\'Alvarez L\'opez, Kordyukov and Leichtnam
\cite[Section~2.1.2, (2.3)]{AKL25}.
Holomorphic families of Laplacians associated with flat
complex vector bundles and nondegenerate symmetric bilinear
forms were also used by Burghelea and Haller
\cite[Proof of Proposition~5.12]{BH07}.

Ornea and Verbitsky \cite[Section~3.4.3]{OVbook} describe forms with
values in powers of \(L\) as automorphic forms on the K\"ahler covering.
They identify the Morse--Novikov complex with the de Rham complex of
these forms \cite[Proposition~18.24 and Corollary~18.25]{OVbook}.
For the complex powers in \cite[Definition~1.1]{OVV18}, a deck transformation
scaling the K\"ahler metric by \(e^{-c}\) scales the automorphic lift of an
\(L^a\)-valued form by \(e^{-ac}\). On the covering, the K\"ahler Laplacian
preserves bidegree and commutes with \(d\) and \(d^c\)
\cite[Theorem~30.15]{OVbook}.

The main difficulty is that the K\"ahler Laplacian on the covering
decreases the weight by one. Indeed, constant rescaling of the metric by
\(e^{-c}\) multiplies the Laplacian by \(e^c\). The Laplacian of the lift
therefore transforms by \(e^ce^{-ac}=e^{-(a-1)c}\). Thus
\(\widetilde\Delta_a\) in \eqref{eq:lap} maps \(L^a\)-valued forms to
\(L^{a-1}\)-valued forms. By \eqref{eq:polynomial}, it depends holomorphically
on \(a\) in the fixed weight frame. We apply the analytic
Fredholm theorem twice. Lemma~\ref{lem:kernel} shows that, for generic
\(a\), the forms in \(\ker\widetilde\Delta_a\) are both
\(d_{a\theta}\)-closed and \(d^c_{a\theta}\)-closed, while
Lemma~\ref{lem:sum} gives the direct sum decomposition
\[
\Lambda^k_{\mathbb C}M
=\ker\widetilde\Delta_a
\oplus\operatorname{im}\widetilde\Delta_{a+1}.
\]
This decomposition, applied at two consecutive weights, proves
Theorem~\ref{thm:main}.

In each degree we first exclude the weights at which either operator
obtained by adding the fixed orthogonal projections in the proofs of
Lemmas~\ref{lem:kernel} and~\ref{lem:sum} fails to be invertible.
These sets are locally finite. A condition at \(a+1\) requires excluding
the translate by \(-1\) of its exceptional set. Only finitely many
degrees and translates occur, so the union is locally finite.

For generic \(a\), we obtain the natural isomorphisms
\[
\bigoplus_{p+q=k}H^{p,q}_{BC}(M,L^a)
\simeq H^k(M,L^a).
\]
For generic \(a\), we also establish the Lefschetz isomorphisms. When
\(\omega\) is \(d_\theta\)-exact, both cohomologies vanish outside the
middle degree for generic weights.

\section{Preliminaries}
\label{sec:preliminaries}

It is smooth \(L^a\)-valued forms that we identify with complex forms
in the unit weight frame determined by \(g\). We use the same \(L^2\) inner
product and Sobolev spaces for all \(a\). Where \(\theta=d\nu\), we have
\[
d(e^{-\nu}\omega)=0,\qquad d(e^{-a\nu}\eta)=e^{-a\nu}d_{a\theta}\eta,\qquad
d^c(e^{-a\nu}\eta)=e^{-a\nu}d^c_{a\theta}\eta.
\]
Consequently,
\begin{equation}\label{eq:square}
d_{a\theta}^2=(d^c_{a\theta})^2=0,\qquad
d_{a\theta}d^c_{a\theta}+d^c_{a\theta}d_{a\theta}=0.
\end{equation}
Writing \(d_{a\theta}=\partial_{a\theta}+\bar\partial_{a\theta}\) by type, we have
\begin{equation}\label{eq:types}
d^c_{a\theta}=i(\bar\partial_{a\theta}-\partial_{a\theta}),\qquad
d_{a\theta}d^c_{a\theta}
=2i\partial_{a\theta}\bar\partial_{a\theta}
=2i(\partial-a\theta^{1,0}\wedge)(\bar\partial-a\theta^{0,1}\wedge).
\end{equation}
For \(\eta\in\Lambda^{p,q}M\), according to orthogonality of distinct types,
we get
\begin{equation}\label{eq:pure}
\|d_{a\theta}\eta\|_{L^2}^2
=\|\partial_{a\theta}\eta\|_{L^2}^2+\|\bar\partial_{a\theta}\eta\|_{L^2}^2
=\|d^c_{a\theta}\eta\|_{L^2}^2.
\end{equation}

By \eqref{eq:types}, the Morse--Novikov and twisted Bott--Chern
cohomology groups \cite[Sections~18.4 and 18.5]{OVbook} are
\[
H^k(M,L^a)=\frac{\ker d_{a\theta}\vert_{\Lambda^k}}
{\operatorname{im}d_{a\theta}\vert_{\Lambda^{k-1}}},\qquad
H^{p,q}_{BC}(M,L^a)=
\frac{\ker d_{a\theta}\vert_{\Lambda^{p,q}}}
{d_{a\theta}d^c_{a\theta}\Lambda^{p-1,q-1}M}.
\]
Forms of negative degree or with a negative type index are zero.

If \(\theta\ne0\) is parallel, then \(H^k(M,L^a)=0\) for
all real \(a\neq 0\) \cite[Theorem~4.5]{LLMP03}. For Tricerri's metric
on the Inoue surface \(S^0\), Otiman \cite[Theorem~3.2]{Otiman18}
proved \(\dim H^2(S^0,L)=\dim H^3(S^0,L)=1\).
Kohno and Pajitnov \cite[Lemma~4.1]{KP14} proved generic constancy of
the twisted Betti numbers along exponential deformations.

The Hodge Laplacian of \(e^{-\nu}g\) on a chart with \(\theta=d\nu\)
acts from weight \(a\) to weight \(a-1\) by
\begin{equation}\label{eq:lap}
\widetilde\Delta_a\eta=e^{(a-1)\nu}\Delta_{e^{-\nu}g}(e^{-a\nu}\eta).
\end{equation}
Adding a constant \(c\) to \(\nu\) gives the factor
\(e^{(a-1)c}e^ce^{-ac}=1\). Thus \(\widetilde\Delta_a\) is global, with symbol
\[
\sigma_2(\widetilde\Delta_a)(\xi)
=e^{(a-1)\nu}|\xi|_{e^{-\nu}g}^2e^{-a\nu}\operatorname{Id}
=|\xi|_g^2\operatorname{Id}.
\]

\begin{lemma}\label{lem:comm}
The operator \(\widetilde\Delta_a\) preserves bidegree and satisfies
\begin{equation}\label{eq:comm}
\widetilde\Delta_a d_{a\theta}=d_{(a-1)\theta}\widetilde\Delta_a,\qquad
\widetilde\Delta_a d^c_{a\theta}=d^c_{(a-1)\theta}\widetilde\Delta_a.
\end{equation}
\end{lemma}
\begin{proof}
By the centrality of the K\"ahler Laplacian
\cite[Theorem~30.15]{OVbook}, \(\Delta_{e^{-\nu}g}\) preserves bidegree
and commutes with \(d\) and \(d^c\). Hence \((\widetilde\Delta_a\eta)^{p,q}
=\widetilde\Delta_a(\eta^{p,q})\). By \eqref{eq:lap},
\begin{align*}
\widetilde\Delta_a d_{a\theta}\eta
&=e^{(a-1)\nu}d\Delta_{e^{-\nu}g}(e^{-a\nu}\eta)
=e^{(a-1)\nu}d(e^{(1-a)\nu}\widetilde\Delta_a\eta)
=d_{(a-1)\theta}\widetilde\Delta_a\eta,\\
\widetilde\Delta_a d^c_{a\theta}\eta
&=e^{(a-1)\nu}d^c\Delta_{e^{-\nu}g}(e^{-a\nu}\eta)
=e^{(a-1)\nu}d^c(e^{(1-a)\nu}\widetilde\Delta_a\eta)
=d^c_{(a-1)\theta}\widetilde\Delta_a\eta.\qedhere
\end{align*}
\end{proof}

We extend the Hodge star complex linearly and take the \(L^2\) inner
product to be linear in the first variable. Unless otherwise indicated,
\(^{*}\) denotes the formal \(L^2\) adjoint for \(g\) in the fixed weight frame.
Let \(\Lambda=(\omega\wedge)^*\). For related commutation identities, see
Angella and Ugarte \cite[Proposition~1.8]{AU16} and Kanda
\cite[Proposition~3.2(ii)]{Kanda25}. We derive \eqref{eq:kid} below
for complex weights with this adjoint convention.

\begin{lemma}\label{lem:adj}
On \(k\)-forms,
\begin{align}
\widetilde\Delta_a
&=d_{(a-1)\theta}d^*_{(k-n-\bar a)\theta}
+d^*_{(k+1-n-\bar a)\theta}d_{a\theta},\label{eq:adj}\\
\widetilde\Delta_a^*&=\widetilde\Delta_{k+1-n-\bar a},\label{eq:star}\\
d^*_{(k-n-\bar a)\theta}
&=\Lambda d^c_{a\theta}-d^c_{(a-1)\theta}\Lambda.\label{eq:kid}
\end{align}
\end{lemma}
\begin{proof}
On \(k\)-forms, \(d^*_{a\theta}=d^*-\bar a\,\iota_{\theta^\sharp}\) and
\(*_{e^{-\nu}g}=e^{(k-n)\nu}*\).
For \(k\geq1\), the outer star in
\(-*_{e^{-\nu}g}d*_{e^{-\nu}g}\) acts on \((2n-k+1)\)-forms. Hence
\begin{align}
d^*_{e^{-\nu}g}(e^{-a\nu}\eta)
&=-e^{(n-k+1)\nu}*d(e^{(k-n-a)\nu}*\eta)\notag\\
&=e^{(1-a)\nu}\big(d^*\eta+(n-k+a)\iota_{\theta^\sharp}\eta\big)
=e^{(1-a)\nu}d^*_{(k-n-\bar a)\theta}\eta.\label{eq:localstar}
\end{align}
Here \(*(\theta\wedge *\eta)=\iota_{\theta^\sharp}\eta\). For \(k=0\)
both sides of \eqref{eq:localstar} vanish. Applying \eqref{eq:localstar}
in degrees \(k\) and \(k+1\) to \eqref{eq:lap} gives \eqref{eq:adj}.
Taking adjoints in the fixed frame yields
\[
\widetilde\Delta_a^*
=d_{(k-n-\bar a)\theta}d^*_{(a-1)\theta}
+d^*_{a\theta}d_{(k+1-n-\bar a)\theta}
=\widetilde\Delta_{k+1-n-\bar a}.
\]

With respect to \(e^{-\nu}g\), the adjoint of \(e^{-\nu}\omega\wedge\)
is \(e^\nu\Lambda\). Since \(d^c=i(\bar\partial-\partial)\), we have
\begin{align*}
[e^\nu\Lambda,\bar\partial]&=-i\partial^*_{e^{-\nu}g},\qquad
[e^\nu\Lambda,\partial]=i\bar\partial^*_{e^{-\nu}g},\\
[e^\nu\Lambda,d^c]
&=i\big(-i\partial^*_{e^{-\nu}g}-i\bar\partial^*_{e^{-\nu}g}\big)
=d^*_{e^{-\nu}g}.
\end{align*}
With this convention the sign of \([\Lambda,d^c]\) differs from the
one in \cite[(30.6)]{OVbook}.
It follows from \eqref{eq:localstar} that
\begin{align*}
d^*_{(k-n-\bar a)\theta}\eta
&=e^{(a-1)\nu}\big(e^\nu\Lambda d^c(e^{-a\nu}\eta)
-d^c(e^{(1-a)\nu}\Lambda\eta)\big)\\
&=\Lambda d^c_{a\theta}\eta-d^c_{(a-1)\theta}\Lambda\eta.\qedhere
\end{align*}
\end{proof}

Substituting \(d^*_{a\theta}=d^*-\bar a\,\iota_{\theta^\sharp}\)
in \eqref{eq:adj}, we get on \(k\)-forms
\begin{equation}\label{eq:polynomial}
\begin{aligned}
\widetilde\Delta_a\eta
&=(d-(a-1)\theta\wedge)\big(d^*\eta+(n-k+a)\iota_{\theta^\sharp}\eta\big)\\
&\quad+\big(d^*+(n-k-1+a)\iota_{\theta^\sharp}\big)(d\eta-a\theta\wedge\eta).
\end{aligned}
\end{equation}
By \eqref{eq:polynomial}, the operators \(\widetilde\Delta_a:L^2_2\to L^2\)
and \(\widetilde\Delta_a\widetilde\Delta_{a+1}:L^2_4\to L^2\) depend
holomorphically on \(a\) in the Sobolev notation of \cite[Definition~18.9]{OVbook}.
Their principal symbols are independent of \(a\). Hence for each \(a_0\in\mathbb C\)
the Rellich lemma gives compact compositions
\begin{equation}\label{eq:compact}
L^2_2\xrightarrow{\ \widetilde\Delta_a-\widetilde\Delta_{a_0}\ } L^2_1
\hookrightarrow L^2,\qquad
L^2_4\xrightarrow{\ \widetilde\Delta_a\widetilde\Delta_{a+1}
-\widetilde\Delta_{a_0}\widetilde\Delta_{a_0+1}\ } L^2_1
\hookrightarrow L^2.
\end{equation}
By \cite[Theorem~18.12]{OVbook}, \(\widetilde\Delta_a\) and
\(\widetilde\Delta_a\widetilde\Delta_{a+1}\) are Fredholm.
Their differences from \(\Delta_g\) and \(\Delta_g^2\) have orders at most
one and three, respectively. By \cite[Chapter~IV, Theorem~5.26]{Kato95},
\begin{align}
\operatorname{ind}\widetilde\Delta_a
&=\operatorname{ind}\Delta_g
=\dim\ker\Delta_g-\dim\ker\Delta_g^*=0,\notag\\
\operatorname{ind}(\widetilde\Delta_a\widetilde\Delta_{a+1})
&=\operatorname{ind}\Delta_g^2=0.\label{eq:index}
\end{align}
By elliptic regularity the kernel elements are smooth and the \(L^2\)-cokernels
are the kernels of the formal adjoints.

\setlength{\abovedisplayskip}{5pt plus 3pt minus 2pt}
\setlength{\belowdisplayskip}{5pt plus 3pt minus 2pt}
\section{Main Results and Applications}
\label{sec:main}
\subsection{Closed forms in the kernel}
Each of the two fixed projections below is an \(L^2\)-orthogonal projection.

\begin{lemma}\label{lem:kernel}
In degree \(k\), outside a locally finite subset of \(\mathbb C\),
\(\dim\ker\widetilde\Delta_a\) is constant and
\begin{equation}\label{eq:ker}
\ker\widetilde\Delta_a\subseteq\ker d_{a\theta}\cap\ker d^c_{a\theta}.
\end{equation}
\end{lemma}
\begin{proof}
On \(2\operatorname{Re}a=k+1-n\), we get from formula \eqref{eq:adj}
\begin{equation}\label{eq:energy}
(\widetilde\Delta_a\eta,\eta)_{L^2}
=\|d^*_{(a-1)\theta}\eta\|_{L^2}^2+\|d_{a\theta}\eta\|_{L^2}^2.
\end{equation}
Choose \(a_0\) on this line such that
\begin{equation}\label{eq:min}
\dim\ker\widetilde\Delta_{a_0}
=\min_{2\operatorname{Re}a=k+1-n}\dim\ker\widetilde\Delta_a.
\end{equation}
Such an \(a_0\) exists since the dimensions are nonnegative integers.
By the adjoint formula \eqref{eq:star},
\(\widetilde\Delta_{a_0}^*=\widetilde\Delta_{a_0}\).
Hence
\[
\|(\widetilde\Delta_{a_0}+\operatorname{pr}_{\ker\widetilde\Delta_{a_0}})\eta\|_{L^2}^2
=\|\widetilde\Delta_{a_0}\eta\|_{L^2}^2+
\|\operatorname{pr}_{\ker\widetilde\Delta_{a_0}}\eta\|_{L^2}^2.
\]
The right-hand side vanishes only for \(\eta=0\).
By \eqref{eq:index} and the finite rank of the projection,
\(\widetilde\Delta_{a_0}+\operatorname{pr}_{\ker\widetilde\Delta_{a_0}}:
L^2_2\to L^2\) is invertible. As operators on \(L^2\),
\begin{align}
&(\widetilde\Delta_a+\operatorname{pr}_{\ker\widetilde\Delta_{a_0}})
(\widetilde\Delta_{a_0}+\operatorname{pr}_{\ker\widetilde\Delta_{a_0}})^{-1}\notag\\
&\qquad=\operatorname{Id}
+(\widetilde\Delta_a-\widetilde\Delta_{a_0})
(\widetilde\Delta_{a_0}+\operatorname{pr}_{\ker\widetilde\Delta_{a_0}})^{-1}.
\label{eq:fredholm}
\end{align}
Formula \eqref{eq:compact} shows that the last term is compact and
holomorphic in \(a\), and vanishes at \(a_0\). The analytic Fredholm theorem
\cite[Theorem~VI.14]{RS80} gives a holomorphic inverse
\((\widetilde\Delta_a+\operatorname{pr}_{\ker\widetilde\Delta_{a_0}})^{-1}:
L^2\to L^2_2\) outside a locally finite set.

For each such \(a\) we have
\begin{equation}\label{eq:lift}
\widetilde\Delta_a\eta=0\quad\Longrightarrow\quad
\eta=(\widetilde\Delta_a+\operatorname{pr}_{\ker\widetilde\Delta_{a_0}})^{-1}
\operatorname{pr}_{\ker\widetilde\Delta_{a_0}}\eta.
\end{equation}
The fixed projection \(\operatorname{pr}_{\ker\widetilde\Delta_{a_0}}\)
is therefore injective on \(\ker\widetilde\Delta_a\).
At the points of \(2\operatorname{Re}a=k+1-n\) where the inverse
in \eqref{eq:lift} exists, \eqref{eq:min} gives
\[
\dim\ker\widetilde\Delta_{a_0}
\leq\dim\ker\widetilde\Delta_a
=\dim\operatorname{pr}_{\ker\widetilde\Delta_{a_0}}(\ker\widetilde\Delta_a)
\leq\dim\ker\widetilde\Delta_{a_0}.
\]
Thus the projection maps \(\ker\widetilde\Delta_a\) onto
\(\ker\widetilde\Delta_{a_0}\). By \eqref{eq:lift} and \eqref{eq:energy},
for each \(\eta\in\ker\widetilde\Delta_{a_0}\),
\begin{align}
\widetilde\Delta_a
(\widetilde\Delta_a+\operatorname{pr}_{\ker\widetilde\Delta_{a_0}})^{-1}\eta&=0,
\label{eq:continue1}\\
d_{a\theta}
(\widetilde\Delta_a+\operatorname{pr}_{\ker\widetilde\Delta_{a_0}})^{-1}\eta&=0.
\label{eq:continue2}
\end{align}
Both left-hand sides are holomorphic \(L^2\)-valued functions.
They vanish on a segment through \(a_0\). The complement of a locally
finite set in \(\mathbb C\) is connected. Pairing with any fixed
\(L^2\)-form and applying the identity theorem gives \eqref{eq:continue1}
and \eqref{eq:continue2} throughout this complement.
By \eqref{eq:lift}--\eqref{eq:continue2}, we have
\begin{align}
\ker\widetilde\Delta_a
&=(\widetilde\Delta_a+\operatorname{pr}_{\ker\widetilde\Delta_{a_0}})^{-1}
(\ker\widetilde\Delta_{a_0})\subseteq\ker d_{a\theta},\notag\\
\dim\ker\widetilde\Delta_a&=\dim\ker\widetilde\Delta_{a_0}.\label{eq:nullity}
\end{align}
Finally, if \(\widetilde\Delta_a\eta=0\), then by Lemma~\ref{lem:comm}
and \eqref{eq:pure},
\[
\widetilde\Delta_a\eta^{p,q}=(\widetilde\Delta_a\eta)^{p,q}=0,
\qquad
\|d^c_{a\theta}\eta^{p,q}\|_{L^2}^2
=\|d_{a\theta}\eta^{p,q}\|_{L^2}^2=0,
\qquad
d^c_{a\theta}\eta=\sum_{p+q=k}d^c_{a\theta}\eta^{p,q}=0.
\]
This proves \eqref{eq:ker}.
\end{proof}

\begingroup
\setlength{\abovedisplayskip}{5pt plus 3pt minus 2pt}
\setlength{\belowdisplayskip}{5pt plus 3pt minus 2pt}
\setlength{\abovedisplayshortskip}{3pt plus 2pt minus 1pt}
\setlength{\belowdisplayshortskip}{4pt plus 3pt minus 2pt}
\setlength{\jot}{2pt}
\subsection{The image at the next weight}
\begin{lemma}\label{lem:sum}
For all \(a\in\mathbb C\) outside a locally finite set and all \(k\),
\begin{equation}\label{eq:sum}
\Lambda^k_{\mathbb C}M
=\ker\widetilde\Delta_a\oplus\operatorname{im}\widetilde\Delta_{a+1}.
\end{equation}
\end{lemma}
\begin{proof}
On \(2\operatorname{Re}a=k-n\), the adjoint formula \eqref{eq:star} gives
\[
\widetilde\Delta_a^*=\widetilde\Delta_{k+1-n-\bar a}=\widetilde\Delta_{a+1},
\qquad
(\widetilde\Delta_a\widetilde\Delta_{a+1}\eta,\eta)_{L^2}
=\|\widetilde\Delta_{a+1}\eta\|_{L^2}^2.
\]
Choose \(a_1\) on this line with \(a_1+1\) outside the exceptional set
of Lemma~\ref{lem:kernel}. Then
\[
\big((\widetilde\Delta_{a_1}\widetilde\Delta_{a_1+1}
+\operatorname{pr}_{\ker\widetilde\Delta_{a_1+1}})\eta,\eta\big)_{L^2}
=\|\widetilde\Delta_{a_1+1}\eta\|_{L^2}^2+
\|\operatorname{pr}_{\ker\widetilde\Delta_{a_1+1}}\eta\|_{L^2}^2.
\]
The right-hand side vanishes only for \(\eta=0\).
Since the projection has finite rank, by \eqref{eq:index},
\[
\operatorname{ind}(\widetilde\Delta_{a_1}\widetilde\Delta_{a_1+1}
+\operatorname{pr}_{\ker\widetilde\Delta_{a_1+1}})
=\operatorname{ind}(\widetilde\Delta_{a_1}\widetilde\Delta_{a_1+1})=0.
\]
Hence \(\widetilde\Delta_{a_1}\widetilde\Delta_{a_1+1}
+\operatorname{pr}_{\ker\widetilde\Delta_{a_1+1}}:L^2_4\to L^2\)
is invertible. As in \eqref{eq:fredholm}, we have
\begin{align*}
&(\widetilde\Delta_a\widetilde\Delta_{a+1}+
\operatorname{pr}_{\ker\widetilde\Delta_{a_1+1}})
(\widetilde\Delta_{a_1}\widetilde\Delta_{a_1+1}
+\operatorname{pr}_{\ker\widetilde\Delta_{a_1+1}})^{-1}\\
&\qquad=\operatorname{Id}
+(\widetilde\Delta_a\widetilde\Delta_{a+1}
-\widetilde\Delta_{a_1}\widetilde\Delta_{a_1+1})
(\widetilde\Delta_{a_1}\widetilde\Delta_{a_1+1}
+\operatorname{pr}_{\ker\widetilde\Delta_{a_1+1}})^{-1}.
\end{align*}
By the compact compositions in \eqref{eq:compact}, the last term is compact,
depends holomorphically on \(a\) and vanishes at \(a_1\). By \cite[Theorem~VI.14]{RS80},
outside a locally finite set we have
\begin{align*}
\ker(\widetilde\Delta_a\widetilde\Delta_{a+1})\cap
(\ker\widetilde\Delta_{a_1+1})^\perp
&\subseteq\ker(\widetilde\Delta_a\widetilde\Delta_{a+1}
+\operatorname{pr}_{\ker\widetilde\Delta_{a_1+1}})=\{0\}.
\end{align*}
Thus \(\operatorname{pr}_{\ker\widetilde\Delta_{a_1+1}}\) is injective
on \(\ker(\widetilde\Delta_a\widetilde\Delta_{a+1})\).
By elliptic regularity, \(\ker\widetilde\Delta_{a+1}\subset C^\infty\subset L^2_4\),
so \(\ker\widetilde\Delta_{a+1}\subseteq
\ker(\widetilde\Delta_a\widetilde\Delta_{a+1})\).
Taking \(a,a+1\) outside the exceptional set of Lemma~\ref{lem:kernel},
by \eqref{eq:nullity} we get
\begin{align*}
\dim\ker\widetilde\Delta_{a+1}
&\leq\dim\ker(\widetilde\Delta_a\widetilde\Delta_{a+1})
\leq\dim\ker\widetilde\Delta_{a_1+1}
=\dim\ker\widetilde\Delta_{a+1}.
\end{align*}
Thus the two kernels coincide.
If \(\eta\in L^2_2\) and \(\widetilde\Delta_{a+1}\eta\in\ker\widetilde\Delta_a\),
elliptic regularity first gives \(\widetilde\Delta_{a+1}\eta\in C^\infty\).
Applying it again gives \(\eta\in C^\infty\subset L^2_4\). Thus
\begin{align}
\ker\widetilde\Delta_a\cap\operatorname{im}\widetilde\Delta_{a+1}
&=\widetilde\Delta_{a+1}\big(\ker(\widetilde\Delta_a\widetilde\Delta_{a+1})\big)
=\widetilde\Delta_{a+1}\big(\ker\widetilde\Delta_{a+1}\big)=\{0\}.\label{eq:trans}
\end{align}
By \eqref{eq:index} and \eqref{eq:nullity},
\begin{align*}
\operatorname{codim}\operatorname{im}\widetilde\Delta_{a+1}
&=\dim\ker\widetilde\Delta_{a+1}
-\operatorname{ind}\widetilde\Delta_{a+1}
=\dim\ker\widetilde\Delta_a .
\end{align*}
Thus \(L^2=\ker\widetilde\Delta_a\oplus\widetilde\Delta_{a+1}(L^2_2)\).
By elliptic regularity,
\[
\ker\widetilde\Delta_a\subseteq\Lambda^k_{\mathbb C}M,\qquad
\widetilde\Delta_{a+1}(L^2_2)\cap\Lambda^k_{\mathbb C}M
=\widetilde\Delta_{a+1}(\Lambda^k_{\mathbb C}M).
\]
This gives \eqref{eq:sum}. The union of the exceptional sets over
\(0\leq k\leq 2n\) is locally finite.
\end{proof}

\endgroup
\subsection{Proof of the twisted \texorpdfstring{\(dd^c\)}{dd-c}-lemma}
\begin{proof}[Proof of Theorem~\ref{thm:main}]
We exclude the exceptional sets of Lemmas~\ref{lem:kernel} and
\ref{lem:sum} and their translates by \(-1\). Thus we can use
\eqref{eq:ker} and \eqref{eq:sum} at \(a\) and \(a+1\) in every degree.
By \eqref{eq:comm},
\begin{align}
\operatorname{im}d_{a\theta}
&=d_{a\theta}\big(\operatorname{im}\widetilde\Delta_{a+1}\big)
=\widetilde\Delta_{a+1}\big(\operatorname{im}d_{(a+1)\theta}\big)
\subseteq\operatorname{im}\widetilde\Delta_{a+1},\label{eq:im}\\
\operatorname{im}d^c_{a\theta}
&=d^c_{a\theta}\big(\operatorname{im}\widetilde\Delta_{a+1}\big)
=\widetilde\Delta_{a+1}\big(\operatorname{im}d^c_{(a+1)\theta}\big)
\subseteq\operatorname{im}\widetilde\Delta_{a+1}.\label{eq:imc}
\end{align}
By the identities \(d_{a\theta}^2=(d^c_{a\theta})^2=0\) in \eqref{eq:square},
both intersections in \eqref{eq:ddc} are contained in
\(\operatorname{im}\widetilde\Delta_{a+1}\cap\ker d_{a\theta}\cap\ker d^c_{a\theta}\).
Let \(\eta\) be a \(k\)-form with
\(d_{a\theta}\widetilde\Delta_{a+1}\eta
=d^c_{a\theta}\widetilde\Delta_{a+1}\eta=0\).
By \eqref{eq:comm},
\[
\widetilde\Delta_{a+1}d_{(a+1)\theta}\eta
=d_{a\theta}\widetilde\Delta_{a+1}\eta=0,\qquad
\widetilde\Delta_{a+1}d^c_{(a+1)\theta}\eta
=d^c_{a\theta}\widetilde\Delta_{a+1}\eta=0.
\]
Applying \eqref{eq:im}, \eqref{eq:imc} and \eqref{eq:trans} at \(a+1\), we obtain
\[
d_{(a+1)\theta}\eta,\ d^c_{(a+1)\theta}\eta\in
\ker\widetilde\Delta_{a+1}\cap\operatorname{im}\widetilde\Delta_{a+2}=\{0\}.
\]
Substituting in \eqref{eq:adj} and \eqref{eq:kid} gives
\begin{align}
\widetilde\Delta_{a+1}\eta
&=d_{a\theta}d^*_{(k-n-1-\bar a)\theta}\eta
+d^*_{(k-n-\bar a)\theta}d_{(a+1)\theta}\eta\notag\\
&=d_{a\theta}\big(\Lambda d^c_{(a+1)\theta}\eta-d^c_{a\theta}\Lambda\eta\big)
=-d_{a\theta}d^c_{a\theta}\Lambda\eta.\label{eq:potential}
\end{align}
The reverse inclusions follow from \eqref{eq:square}.
\end{proof}

\begin{proof}[Proof of Corollary~\ref{cor:OVV}]
A locally finite subset of \(\mathbb C\) meets each compact real interval
in finitely many points. Its intersection with \(\mathbb R\) is discrete and countable. For a \(d_{a\theta}\)-exact \((1,1)\)-form \(\eta\), \eqref{eq:pure} gives
\[
\|d^c_{a\theta}\eta\|_{L^2}^2=\|d_{a\theta}\eta\|_{L^2}^2=0.
\]
By \eqref{eq:ddc} and \eqref{eq:types} there is a smooth complex function \(f\) with
\[
\eta=d_{a\theta}d^c_{a\theta}f
=2i(\partial-a\theta^{1,0}\wedge)(\bar\partial f-af\theta^{0,1}).
\]
If \(\eta\) is real, then
\(\eta=\operatorname{Re}(d_{a\theta}d^c_{a\theta}f)
=d_{a\theta}d^c_{a\theta}\operatorname{Re}f\), since \(a\in\mathbb R\).
\end{proof}

\subsection{The cohomological form of Theorem~\ref{thm:main}}
\begin{lemma}\label{lem:representatives}
Outside the exceptional set in the proof of Theorem~\ref{thm:main},
the natural maps
\begin{equation}\label{eq:classes}
\ker\widetilde\Delta_a\vert_{\Lambda^k}
\longrightarrow\bigoplus_{p+q=k}H^{p,q}_{BC}(M,L^a)
\longrightarrow H^k(M,L^a)
\end{equation}
are isomorphisms.
\end{lemma}
\begin{proof}
By \eqref{eq:ker}, \eqref{eq:sum} and \eqref{eq:im},
\[
\ker d_{a\theta}
=\ker\widetilde\Delta_a\oplus
\big(\operatorname{im}\widetilde\Delta_{a+1}\cap\ker d_{a\theta}\big),\qquad
\operatorname{im}d_{a\theta}
\subseteq\operatorname{im}\widetilde\Delta_{a+1}\cap\ker d_{a\theta}.
\]
If \(d_{a\theta}\widetilde\Delta_{a+1}\eta=0\), then
\eqref{eq:comm}, \eqref{eq:im}, \eqref{eq:trans} and \eqref{eq:adj} give
\[
d_{(a+1)\theta}\eta\in\ker\widetilde\Delta_{a+1}
\cap\operatorname{im}\widetilde\Delta_{a+2}=\{0\},\qquad
\widetilde\Delta_{a+1}\eta=d_{a\theta}d^*_{(k-n-1-\bar a)\theta}\eta.
\]
Hence \(\ker d_{a\theta}=\ker\widetilde\Delta_a\oplus\operatorname{im}d_{a\theta}\).
By Lemma~\ref{lem:comm}, both summands of \eqref{eq:sum} are stable under
type projections. Uniqueness in \eqref{eq:sum} and
\eqref{eq:pure}, \eqref{eq:ddc}, \eqref{eq:types} give
\begin{align*}
\ker d_{a\theta}\vert_{\Lambda^{p,q}}
&=\ker\widetilde\Delta_a\vert_{\Lambda^{p,q}}\oplus
\big(\operatorname{im}d_{a\theta}\cap\ker d^c_{a\theta}\cap\Lambda^{p,q}M\big)\\
&=\ker\widetilde\Delta_a\vert_{\Lambda^{p,q}}\oplus
d_{a\theta}d^c_{a\theta}\Lambda^{p-1,q-1}M .
\end{align*}
Taking the classes of the type components gives the first isomorphism
in \eqref{eq:classes}. Taking the class of their sum gives the second.
\end{proof}

\begingroup
\setlength{\abovedisplayskip}{5pt plus 3pt minus 2pt}
\setlength{\belowdisplayskip}{5pt plus 3pt minus 2pt}
\setlength{\abovedisplayshortskip}{3pt plus 2pt minus 1pt}
\setlength{\belowdisplayshortskip}{4pt plus 3pt minus 2pt}
\setlength{\jot}{2pt}
\subsection{An application to the Lefschetz map}
\label{sec:lefschetz}
Angella, Otiman and Tardini \cite[Theorem~2.7]{AOT18} showed that
Lefschetz isomorphisms at every real weight force the Lee form to be exact.
Istrati and Otiman \cite[Corollary~6.10]{IO19} studied the map
\([\eta]\mapsto[\omega\wedge\eta]\) from ordinary to twisted cohomology
on Oeljeklaus--Toma manifolds.
For \(1\le k\le n\), Kanda \cite[Theorem~4.4, Definition~4.7 and
Conjecture~4.11]{Kanda25} proved duality on subspaces of harmonic forms
and conjectured it on the full twisted cohomology at \(a=(k-n)/2\).
This prescribed weight may lie in the exceptional set below.

\begin{theorem}\label{thm:lef}
Let \((M,\omega,\theta)\) be a compact LCK manifold of complex dimension
\(n\). For all \(a\in\mathbb C\) outside a locally finite set and
\(p+q=k\leq n\), multiplication by \(\omega^{n-k}\) induces isomorphisms
\begin{align}
H^k(M,L^a)&\xrightarrow{\ \simeq\ } H^{2n-k}(M,L^{a+n-k}),\label{eq:lef}\\
H^{p,q}_{BC}(M,L^a)&\xrightarrow{\ \simeq\ }
H^{n-q,n-p}_{BC}(M,L^{a+n-k}).\label{eq:lefbc}
\end{align}
If \(\omega=d_\theta\alpha\), then outside a locally finite set,
\begin{equation}\label{eq:middle}
H^k(M,L^a)=0,\qquad H^{p,q}_{BC}(M,L^a)=0,\qquad p+q=k\ne n.
\end{equation}
\end{theorem}
\begin{proof}
Choose \(a\) so that \(a-n,\ldots,a,\ldots,a+n\) all lie outside the
exceptional set of Lemma~\ref{lem:representatives}. This excludes only
finitely many translates of a locally finite set. Since
\(d\omega=\theta\wedge\omega\) and \(d^c\omega=\theta^c\wedge\omega\),
we get
\begin{align*}
d_{(a+n-k)\theta}(\omega^{n-k}\wedge\eta)
&=\omega^{n-k}\wedge\big(d\eta-a\theta\wedge\eta\big)
=\omega^{n-k}\wedge d_{a\theta}\eta,\\
d^c_{(a+n-k)\theta}(\omega^{n-k}\wedge\eta)
&=\omega^{n-k}\wedge\big(d^c\eta-a\theta^c\wedge\eta\big)
=\omega^{n-k}\wedge d^c_{a\theta}\eta.
\end{align*}
In particular,
\[
d_{(a+n-k)\theta}d^c_{(a+n-k)\theta}(\omega^{n-k}\wedge\eta)
=d_{(a+n-k)\theta}(\omega^{n-k}\wedge d^c_{a\theta}\eta)
=\omega^{n-k}\wedge d_{a\theta}d^c_{a\theta}\eta.
\]
Thus both maps are well defined. On the K\"ahler chart, by
\cite[Theorem~30.15]{OVbook},
\begin{align*}
\widetilde\Delta_{a+n-k}(\omega^{n-k}\wedge\eta)
&=e^{(a+n-k-1)\nu}\Delta_{e^{-\nu}g}
\big((e^{-\nu}\omega)^{n-k}\wedge e^{-a\nu}\eta\big)\\
&=\omega^{n-k}\wedge e^{(a-1)\nu}\Delta_{e^{-\nu}g}(e^{-a\nu}\eta)
=\omega^{n-k}\wedge\widetilde\Delta_a\eta .
\end{align*}
By \cite[Section~2.4]{Kanda25}, \(\omega^{n-k}\wedge\) is pointwise
injective on \(k\)-forms. Since \mbox{\(\binom{2n}{k}=\binom{2n}{2n-k}\)}, we obtain
\[
\omega^{n-k}\wedge\colon\Lambda^k_{\mathbb C}M
\xrightarrow{\ \simeq\ }\Lambda^{2n-k}_{\mathbb C}M,\qquad
\widetilde\Delta_{a+n-k}(\omega^{n-k}\wedge\eta)=0
\ \Longleftrightarrow\ \widetilde\Delta_a\eta=0.
\]
Since \((p+n-k,q+n-k)=(n-q,n-p)\), \eqref{eq:classes} gives
\eqref{eq:lef} and \eqref{eq:lefbc}.

If \(\omega=d_\theta\alpha\), the Lefschetz map on Morse--Novikov
cohomology vanishes for \(k<n\). For real weights, see
\cite[Remark~4.12]{Kanda25}. The same calculation works for every complex weight.
Indeed, for \(d_{a\theta}\eta=0\),
\begin{align*}
d_{(a+n-k)\theta}(\alpha\wedge\omega^{n-k-1}\wedge\eta)
&=d_\theta\alpha\wedge\omega^{n-k-1}\wedge\eta
-\alpha\wedge\omega^{n-k-1}\wedge d_{a\theta}\eta\\
&=(d\alpha-\theta\wedge\alpha)\wedge\omega^{n-k-1}\wedge\eta
=\omega^{n-k}\wedge\eta.
\end{align*}
Thus both groups in \eqref{eq:lef} vanish for \(k<n\).
For \(k>n\), both \(a+n-k\) and \(a+n-k+n-(2n-k)=a\) lie outside
the exceptional set of Lemma~\ref{lem:representatives}. The preceding
argument in degree \(2n-k\) therefore gives
\[
0=H^{2n-k}(M,L^{a+n-k})\xrightarrow{\ \simeq\ } H^k(M,L^a).
\]
Now \eqref{eq:classes} gives \eqref{eq:middle}.
\end{proof}

\endgroup
\begin{remark*}
Let \(M\) be the blow-up of a Hopf manifold of dimension \(n\ge3\) at a
point. By \cite[Lemma~37.15 and Claim~37.17]{OVbook}, we can take
\(\theta=0\) near the exceptional divisor \(\mathbb P^{n-1}\) and choose a first
Chern form \(\eta\) of the divisor line bundle with \(\operatorname{supp}\eta\)
contained in this neighborhood. Since its restriction represents
\(c_1(\mathcal O(-1))\),
\[
d_{a\theta}\eta=0,\qquad
\int_{\mathbb P^{n-1}}\omega^{n-2}\wedge\eta
=-\int_{\mathbb P^{n-2}}\omega^{n-2}<0 .
\]
Since \(\theta\) vanishes on the divisor, Stokes' theorem gives
\([\omega^{n-2}\wedge\eta]\ne0\) in the targets of
\eqref{eq:lef} and \eqref{eq:lefbc}.
For the twisted Bott--Chern blow-up formula, see Meng \cite[Proposition~4.15]{Meng20}.
\end{remark*}

\section*{Declaration on the use of AI}

\vspace{-6pt}
{\small\setlength{\baselineskip}{11.5pt}
We used GPT~6 Astra (OpenAI) to help develop our ideas for the proof of
Theorem~\ref{thm:main}. AI produced the first draft. We take responsibility
for all mathematical arguments and conclusions. With AI assistance, we replaced
local holomorphic bases by fixed orthogonal projections and applied the analytic
Fredholm theorem \cite[Theorem~VI.14]{RS80} twice. In Section~3.1 we used
analytic continuation to prove that the forms in \(\ker\widetilde\Delta_a\)
are \(d_{a\theta}\)-closed and \(d^c_{a\theta}\)-closed for generic \(a\).
In Section~3.3 we applied the direct sum decomposition \eqref{eq:sum} of Section~3.2
at weights \(a\) and \(a+1\) to prove the twisted \(dd^c\)-lemma.
In Section~3.4 we decomposed the kernel representatives by type to obtain
the isomorphisms in \eqref{eq:classes}. AI also helped us derive the Lefschetz
isomorphisms, work out the Hopf blow-up example, check the adjoint formulas,
review the literature and proofread the \LaTeX{} source, including its spacing and punctuation.\par}

\end{document}